\documentclass[11pt,a4paper,reqno]{amsart}

\usepackage[T1]{fontenc}
\usepackage{lmodern}
\usepackage{amsmath,amssymb,amsfonts}
\usepackage[a4paper,margin=25mm,headheight=14pt,headsep=7mm]{geometry}
\usepackage{microtype}
\usepackage{hyperref}
\usepackage{float}

\hypersetup{
  hidelinks,
  unicode=true,
  pdftitle={Binomial Series with Harmonic Numbers via WZ Seeds and Taylor Coefficients},
  pdfauthor={Qing-Hu Hou and Xin-Jia Hou},
  pdfsubject={Binomial series identities proved using WZ seeds and Taylor coefficients},
  pdfkeywords={WZ method, WZ seeds, harmonic numbers, binomial series, Taylor coefficients}
}

\numberwithin{equation}{section}
\theoremstyle{definition}
\newtheorem{definition}{Definition}[section]
\newtheorem{lemma}{Lemma}[section]
\newtheorem{theorem}{Theorem}[section]

\newcommand{\LL}{\mathcal L}
\allowdisplaybreaks[1]
\title[Binomial series via WZ seeds]{Binomial Series with Harmonic Numbers\protect\\
  via WZ Seeds and Taylor Coefficients}

\author[Q.-H. Hou]{Qing-Hu Hou}
\address{School of Mathematics and KL-AAGDM,
Tianjin University, Tianjin 300350, China}
\email{qh\_hou@tju.edu.cn}

\author[X.-J. Hou]{Xin-Jia Hou}
\address{School of Mathematics and KL-AAGDM,
Tianjin University, Tianjin 300350, China}
\email{xj\_hou2@tju.edu.cn}

\date{}

\subjclass[2020]{Primary 33C20; Secondary 05A19, 11M06, 33F10}
\keywords{WZ method, WZ seeds, binomial series, harmonic numbers,
  Taylor coefficients, symbolic computation}

\providecommand{\hh}{\tfrac12}
\begin{document}
\begin{abstract}
We prove twenty-seven binomial series identities in thirteen families
proposed by Zhi-Wei Sun using WZ seeds and Taylor coefficients of
order at most two. Several identities follow from a single WZ pair.
We also show how Taylor coefficients arising from different WZ pairs
can be combined to establish related identities.
We illustrate how a difference correction removes a boundary
term and how restricting the parameters to a line or a plane
simplifies coefficient extraction. Two different WZ seeds lead
to closely related inverse binomial sums. A change of summation
indices preserves the summand on one edge of a WZ pair while
ensuring decay on the other boundaries.
We used OpenAI's ChatGPT to assist with manuscript preparation.
\end{abstract}
\maketitle
\section{Introduction}
\label{sec:introduction}

In this paper, we are concerned with the evaluation of infinite
series involving binomial coefficients and harmonic numbers of the form
\[
\sum_{n=n_0}^{\infty}
z^n\prod_{j=1}^{r}
\binom{a_jn+b_j}{c_jn+d_j}^{\varepsilon_j}
\bigl(R_1(n)L(n)+R_2(n)\bigr)=C,
\]
where $z\in\mathbb C$, $\varepsilon_j\in\mathbb Z$,
$R_1(n),R_2(n)\in\mathbb Q(n)$, and $L(n)$ is a linear
combination of harmonic numbers and generalized harmonic numbers
with indices depending linearly on $n$.
The constant $C$ typically involves powers of $\pi$, logarithms,
zeta values, or Dirichlet $L$-values.

The study of rapidly convergent series for $1/\pi$ dates back
to the celebrated work of Ramanujan. A classical Ramanujan-type
identity is
\begin{equation*}
	\sum_{n=0}^{\infty}
	\frac{(-1)^n(4n+1)(\frac12)_n^3}{(n!)^3}
	=\frac{2}{\pi},
\end{equation*}
for which Ekhad and Zeilberger \cite{EkhadZeilberger1994}
gave a proof using the Wilf--Zeilberger (WZ) method.
The method has also been successfully applied to the evaluation
of other mathematical constants. For example, Amdeberhan and
Zeilberger \cite{AmdeberhanZeilberger1997} obtained
\begin{equation*}
	\sum_{n=1}^{\infty}
	\frac{(-1)^{n-1}(205n^2-160n+32)}
	{2n^5\binom{2n}{n}^{5}}
	=\zeta(3)
\end{equation*}
by WZ acceleration.

A natural extension of these identities involves harmonic numbers,
which arise in the Taylor expansions of Gamma quotients.
Sun \cite{Sun} proposed numerous conjectural identities of this kind.
Building on the WZ method \cite{WilfZeilberger,WilfZeilberger1992}
and the work of Gessel \cite{Gessel}, Au \cite{AuSeeds} introduced
the notion of a WZ seed for constructing parameter-dependent WZ pairs.
Applications to series involving harmonic numbers were studied by
Au \cite{AuHarmonic} and Hou and Sun \cite{HouSun}, while
Hou and Mu \cite{HouMu} recently developed a construction method
for WZ seeds.

In this paper, we prove twenty-seven identities associated with
Conjectures~4.21, 4.23, 4.25, 4.27, 4.29, 4.31, 4.33, 5.7, 5.9, 5.15,
5.17, 5.25, and~5.33(i) of Sun \cite{Sun}, including those in
Remarks~5.16 and~5.18.
Related results were obtained by Chu \cite{Chu2020}
and Li and Chu \cite{LiChu2026}.
In a recent preprint, Palant \cite{Palant2026} also
considered the identities in
Theorems~\ref{thm:421} and~\ref{thm:425}--\ref{thm:B}
using different approaches.

Our results also answer a question of Sun \cite{SunMO}
concerning the three identities in Theorem~\ref{thm:C}.
Our approach combines WZ seeds with multivariate Taylor
coefficient extraction. By suitably transforming the initial
hypergeometric term, we simplify coefficient extraction and derive
several identities sharing the same hypergeometric part from a single
WZ pair. We also combine Taylor coefficients from different WZ pairs.
In Theorem~\ref{thm:57}, two WZ pairs derived from the Dougall
${}_5F_4$ and Gauss ${}_2F_1$ seeds yield two harmonic-number identities.

\subsection{Construction and transformation of WZ pairs}

Recall that a pair of bivariate hypergeometric terms $(F,G)$
is called a WZ pair if
\begin{equation}\label{eq:WZ}
	F(n+1,k)-F(n,k)=G(n,k+1)-G(n,k).
\end{equation}
We apply Zeilberger's algorithm~\cite{Zeil1991} to $F(n,k)$
with summation index $k$. When the resulting relation has the form
$c(n)\Delta_n F=\Delta_k(RF)$ with $c(n)\ne0$, we take
$G=RF/c(n)$ and verify \eqref{eq:WZ} symbolically.

\begin{definition}[Au \cite{AuSeeds}]
	A proper hypergeometric term $f(a_1,\ldots,a_s,k)$ is called
	a \emph{WZ seed} if, for arbitrary integers $A_1,\ldots,A_s,K$,
	the term
	\[
	F(n,k)=f(a_1+A_1n,\ldots,a_s+A_sn,k+Kn)
	\]
	admits a hypergeometric WZ mate.
\end{definition}

Given a target summand with hypergeometric part $f_n$,
we seek a specialization of a WZ seed of the form
\begin{equation*}
	F_0(n,k)=\operatorname{Seed}
	(An+a_0+a,Bn+b_0+b,Cn+c_0+c,\ldots,Kn+k_0+m+k),
\end{equation*}
where $A,B,C,\ldots,K\in\mathbb Z$, such that, at suitable
parameter values, $G(n,0)$ is similar to $f_n$, that is,
\[
\frac{G(n,0)}{f_n}\in\mathbb Q(n).
\]
In addition to the specializations obtained by Au's search
\cite{AuSeeds}, we use a rational grid of offsets in $[0,1)$
and retain $a,b,c,\ldots,m$ as auxiliary parameters.

A key feature of our approach is to transform the initial
term $F_0$ so that its WZ mate $G(n,0)$ matches the
hypergeometric part of the target summand as closely as
possible, ideally up to a constant factor. These transformations
also help remove apparent singularities and common zeros,
reduce the order of Taylor expansion required, and eliminate
unwanted boundary contributions. In this way, the desired
harmonic-number identities can often be recovered by simple
low-order coefficient extraction. The main transformations
are summarized below.

\begin{enumerate}
	
	\item \textbf{Index and parameter transformations.}
	We apply suitable index transformations and parameter
	shifts, such as
	\[
	k\mapsto-k-1,\qquad
	k\mapsto-k,\qquad
	n\mapsto n-1,\qquad
	m\mapsto m+1,
	\]
	to adjust the arguments of the Gamma factors and the
	summation ranges. These transformations may also bring
	different seed specializations into a common parameter
	family. See, for example, Theorems~\ref{thm:421}--%
	\ref{thm:429} and~\ref{thm:D}.
	
	We may also employ an index transformation of the form
	$n\mapsto n+rk$, where $r$ is a positive integer.
	Given a WZ pair $(\widetilde F,\widetilde G)$, we define
	\[
	\begin{aligned}
		F(n,k)
		&=\widetilde F(n+rk+r,k)
		+\sum_{j=0}^{r-1}\widetilde G(n+rk+j,k),\\
		G(n,k)
		&=\widetilde G(n+rk,k).
	\end{aligned}
	\]
	A direct calculation shows that
	$\Delta_nF=\Delta_kG$ and
	$G(n,0)=\widetilde G(n,0)$.
	This transformation can improve the boundary behavior
	while preserving the desired summand, as illustrated
	in Theorem~\ref{thm:533} with $r=2$.
	
	\item \textbf{Gamma-function transformations.}
	We use the recurrence and reflection formulas
	\[
	\Gamma(z+1)=z\Gamma(z),\qquad
	\Gamma(z)\Gamma(1-z)=\frac{\pi}{\sin(\pi z)},
	\]
	together with Gauss's multiplication formula
	\[
	\prod_{j=0}^{q-1}\Gamma\left(z+\frac{j}{q}\right)
	=(2\pi)^{(q-1)/2}q^{1/2-qz}\Gamma(qz),
	\qquad q\in\mathbb Z_{\geq2}.
	\]
	In particular, for $q=2$, we have
	\[
	\Gamma(z)\Gamma\left(z+\frac12\right)
	=2^{1-2z}\sqrt{\pi}\,\Gamma(2z).
	\]
	These formulas simplify Gamma quotients, resolve
	apparent singularities, and facilitate the conversion
	between Gamma functions, Pochhammer symbols, and
	binomial coefficients.
	
	\item \textbf{Parameter-dependent normalization.}
	Multiplying both members of a WZ pair by a common factor
	$C(\mathbf p)$ independent of $n$ and $k$ preserves the
	WZ relation and its rational certificate.
	A suitable normalization may cancel common zeros or poles
	and reduce the order of coefficient extraction.
	For instance, in Theorem~\ref{thm:A}, cancelling the common
	factor $\sin(\pi(a+1))\sin(\pi(b+1))$ reduces the required
	Taylor expansion from third order to first order.
	
	Moreover, in view of the expansions
	\[
	2^{\lambda x}=1+\lambda x\log 2+O(x^2),
	\qquad
	\cos^2(\pi x)=1-\pi^2x^2+O(x^4),
	\]
	suitable exponential or trigonometric factors may absorb
	the terms involving $\log 2$ or $\pi^2$ in the coefficient
	extraction operators. In particular, the normalization
	used in Theorem~\ref{thm:C} allows a second-order
	multivariate coefficient extraction to be expressed as
	a univariate coefficient extraction along a parameter line.
	
	\item \textbf{Auxiliary difference transformations.}
	Auxiliary differences can improve the asymptotic decay
	of hypergeometric terms, eliminate nonvanishing boundary
	contributions, and facilitate coefficient extraction.
	Since the forward difference operators commute, the transformation
	\[
	(F,G)\longmapsto(F+\Delta_kH,G+\Delta_nH)
	\]
	preserves the WZ relation.
	
	In Theorems~\ref{thm:425}--\ref{thm:429}, we choose
	$H(n,k)=kE(n,k)$ so that $\Delta_kH$ cancels the leading
	asymptotic term of $F$ as $k\to\infty$, while $\Delta_nH$
	eliminates the nondecaying part of $G$.
	Since $H(n,0)=0$, the desired summand $G(n,0)$
	and all its Taylor coefficients remain unchanged.
	
	The transformation $n\mapsto n+rk$ in item~(1) also fits
	into this framework by taking
	\[
	H(n,k)=\sum_{j=0}^{rk-1}\widetilde G(n+j,k),
	\]
	with the empty sum understood to be zero.
	In Theorem~\ref{thm:533}, the choice $r=2$ restricts
	the shifted arguments $(N,k)$ to $2k\leq N$, where
	the auxiliary terms decay exponentially.
	
	Alternatively, we may decompose
	\[
	F=A+\Delta_kH,\qquad \Delta_nA=\Delta_kQ,
	\]
	so that $G=Q+\Delta_nH$ is a WZ mate of $F$.
	In Theorem~\ref{thm:F}, the sum of $\Delta_nH(n,0)$
	telescopes to $-H(0,0)$, which vanishes on the parameter
	plane $1+c+m=0$, leaving $Q(n,0)$ for coefficient extraction.
	
\end{enumerate}

\subsection{Taylor coefficient extraction}

Summing the WZ relation \eqref{eq:WZ} and verifying the
boundary conditions, we obtain
\begin{equation*}
	\sum_{n=n_0}^{\infty}G(n,0;\mathbf p)
	=\sum_{k=0}^{\infty}F(n_0,k;\mathbf p).
\end{equation*}
Under local uniform convergence, we expand both sides termwise
at a suitable point $\mathbf p_0$
and seek a coefficient-extraction operator
\[
\mathcal L=\sum_{j=1}^{s}\lambda_j[M_j]
\quad\text{such that}\quad
\mathcal LG(n,0;\mathbf p)=T_n,
\]
where $[M_j]$ denotes extraction of the coefficient of
the monomial $M_j$ in the Taylor expansion in
$\mathbf p-\mathbf p_0$, and $T_n$ is the target summand.

The procedure \texttt{FindOperator} in our Maple package
\texttt{HyperTaylor} determines the constants $\lambda_j$
by solving the linear system obtained by specializing $n$
at finitely many integers. We then use \texttt{ApplyOperator} and simplify the result
symbolically to verify the identity for general $n$.

More generally, suppose that $r$ WZ pairs yield the identities
\[
 \sum_{n=n_0}^\infty G_i(n,0;\mathbf p_i)
 =\sum_{k=0}^\infty F_i(n_0,k;\mathbf p_i),
 \qquad i=1,\ldots,r.
\]
For each $i$, we choose a center $\mathbf p_{i,0}$ and seek operators
\[
 \mathcal L_i=\sum_{j=1}^{s_i}\lambda_{ij}[M_{ij}]
 \quad\text{such that}\quad
 \sum_{i=1}^r\mathcal L_iG_i(n,0;\mathbf p_i)=T_n.
\]
Applying each operator to its corresponding identity and summing gives
\[
 \sum_{n=n_0}^\infty T_n
 =\sum_{k=0}^\infty\sum_{i=1}^r\mathcal L_iF_i(n_0,k;\mathbf p_i).
\]
The procedures \texttt{FindJointOperators} and \texttt{JointWeights}
in \texttt{HyperTaylor} determine the $\lambda_{ij}$ from a single
linear system using Taylor coefficients of all the $G_i(n,0;\mathbf p_i)$.
We use \texttt{ApplyJointOperator} to form the linear combination
and verify it symbolically for general $n$, as in Theorem~\ref{thm:57}.

\subsection{Notation and preliminaries}
Throughout this paper, we use the notation
\[
H_n^{(r)}=\sum_{j=1}^{n}\frac1{j^r},
\qquad H_n=H_n^{(1)},\qquad H_0^{(r)}=0.
\]
The Pochhammer symbol is defined by
$(a)_0=1$ and $(a)_n=\Gamma(a+n)/\Gamma(a)$.
The generalized hypergeometric series is denoted by
\[
{}_pF_q\left(
\begin{matrix}
	a_1,\ldots,a_p\\
	b_1,\ldots,b_q
\end{matrix};z
\right)
=
\sum_{n=0}^{\infty}
\frac{(a_1)_n\cdots(a_p)_n}
{(b_1)_n\cdots(b_q)_n}
\frac{z^n}{n!}.
\]

Writing $\psi(z)=\Gamma'(z)/\Gamma(z)$, we frequently
use the identities
\[
\psi^{(r-1)}(z+n)-\psi^{(r-1)}(z)
=
(-1)^{r-1}(r-1)!
\sum_{j=0}^{n-1}\frac1{(z+j)^r},
\]
and
\[
\sum_{j=0}^{n-1}\frac1{(j+\frac12)^r}
=2^rH_{2n}^{(r)}-H_n^{(r)},
\qquad
H_n^{(r)}=H_{n-1}^{(r)}+\frac1{n^r}.
\]

We also write
\[
\beta(s)=\sum_{n=0}^{\infty}
\frac{(-1)^n}{(2n+1)^s}
=L(s,\chi_{-4}),
\qquad G=\beta(2),
\]
where $G$ denotes Catalan's constant, and
\[
K=L(2,\chi_{-3})
=\sum_{n=0}^{\infty}
\left(\frac1{(3n+1)^2}-\frac1{(3n+2)^2}\right).
\]
Finally, we use the odd zeta sums and multiple $t$-values
\[
t(s)=(1-2^{-s})\zeta(s),
\qquad
t(2,1)=
\sum_{\substack{r>s\geq1\\r,s\ {\rm odd}}}
\frac1{r^2s}.
\]
By Hoffman \cite{Hoffman2019}, we have
\[
t(2,1)=t(2)\log2-\frac12t(3).
\]

Section~\ref{sec:results} lists the identities in the order of
Sun's conjectures. Section~\ref{sec:examples} presents five representative proofs. Section~\ref{sec:verification} gives the transformations
and coefficient operators for the other eight theorems.
Appendix~\ref{app:auxiliary-summation} provides the auxiliary
series evaluation required in the proof of Theorem~\ref{thm:C}.

\begingroup
\setlength{\abovedisplayskip}{5pt plus 1pt minus 1pt}
\setlength{\belowdisplayskip}{5pt plus 1pt minus 1pt}
\setlength{\abovedisplayshortskip}{2pt}
\setlength{\belowdisplayshortskip}{3pt}
\section{Main results}\label{sec:results}

Each polynomial $P$ is defined separately for the theorem in which it occurs. We use
$G$ for Catalan's constant in \eqref{eq:B1} and $G(n,k)$ for a WZ mate.
\par\small
\begin{theorem}[Conjecture 4.21 of Sun \cite{Sun}]\label{thm:421}
Let $P(n)=77n^2-53n+10$. We have
\begin{equation}\label{eq:421a}
 \sum_{n=1}^\infty
 \frac{P(n)(H_{2n-1}-H_{n-1})-\dfrac{209n^2-113n+18}{2n}}
 {n(3n-1)(3n-2)(-2)^n\binom{4n}{n}}=3\log^2 2,
\end{equation}
and
\begin{equation}\label{eq:421b}
 \sum_{n=1}^\infty
 \frac{P(n)(2H_{4n-1}-H_{2n-1}-H_{n-1})+11n-27+\dfrac6n}
 {n(3n-1)(3n-2)(-2)^n\binom{4n}{n}}=-\frac{\pi^2}{2}.
\end{equation}
\end{theorem}

\begin{theorem}[Conjecture 4.23 of Sun \cite{Sun}]\label{thm:423}
Let $P(n)=415n^2-343n+62$.
We have
\begin{equation}\label{eq:423}
 \sum_{n=1}^{\infty}
 \frac{P(n)(H_{4n-1}-H_{n-1})-\dfrac{581n^2-229n-6}{4n}}
 {n(3n-1)(3n-2)(-8)^n\binom{4n}{n}}
 =-\frac{\pi^2}{4}.
\end{equation}
\end{theorem}

\begin{theorem}[Conjecture 4.25 of Sun \cite{Sun}]\label{thm:425}
Let $P(n)=88n^3+108n^2+36n+3$. We have
\begin{equation}\label{eq:425a}
 \sum_{n=0}^\infty
 \frac{\bigl(P(n)(2H_{2n}-3H_n)+40n^2+56n+14\bigr)
 \binom{3n}{n}\binom{4n}{n}^2}{(3n+1)(3n+2)1024^n}
 =\frac{32\log 2}{\pi},
\end{equation}
and
\begin{equation}\label{eq:425b}
 \sum_{n=0}^\infty
 \frac{\bigl(P(n)(2H_{4n}-3H_{2n})+40n^2+32n+8\bigr)
 \binom{3n}{n}\binom{4n}{n}^2}{(3n+1)(3n+2)1024^n}
 =\frac{16\log 2}{\pi}.
\end{equation}
\end{theorem}

\begin{theorem}[Conjecture 4.27 of Sun \cite{Sun}]\label{thm:427}
Let $P(n)=368n^3+400n^2+118n+9$. We have
\begin{equation}\label{eq:427a}
 \sum_{n=0}^\infty
 \frac{\bigl(P(n)(H_{2n}+H_n)-128n^2-136n-31\bigr)
 \binom{3n}{n}\binom{4n}{n}^2}{(3n+1)(3n+2)4096^n}
 =-\frac{64\log 2}{\pi},
\end{equation}
and
\begin{equation}\label{eq:427b}
 \sum_{n=0}^\infty
 \frac{\bigl(P(n)(2H_{4n}-5H_{2n})+192n^2+212n+46\bigr)
 \binom{3n}{n}\binom{4n}{n}^2}{(3n+1)(3n+2)4096^n}
 =\frac{96\log 2}{\pi}.
\end{equation}
\end{theorem}

\begin{theorem}[Conjecture 4.29 of Sun \cite{Sun}]\label{thm:429}
Let $P(n)=896n^3+992n^2+296n+21$. We have
\begin{equation}\label{eq:429a}
 \sum_{n=0}^\infty
 \frac{\bigl(P(n)(4H_{4n}-4H_{2n}+3H_n)-576n^2-544n-110\bigr)
 \binom{3n}{n}\binom{4n}{n}^2}{(3n+1)(3n+2)(-2^{14})^n}=-\frac{256\log 2}{\pi}.
\end{equation}
\end{theorem}
\begin{theorem}[Conjecture 4.31 of Sun \cite{Sun}]\label{thm:A}
Let $P(n)=74n^3-84n^2+29n-3$.
We have
\begin{equation}\label{eq:A1}
\sum_{n=1}^\infty\frac{\bigl(P(n)(3H_{2n-1}-4H_{n-1})-57n^2+33n-5\bigr)256^n}{n^3(3n-1)(3n-2)\binom{3n}{n}\binom{4n}{n}^2}=24\pi^2\log 2-84\zeta(3),
\end{equation}
and
\begin{equation}\label{eq:A2}
\sum_{n=1}^\infty\frac{\bigl(P(n)(4H_{4n-1}-7H_{2n-1})+51n^2-15n-1\bigr)256^n}{n^3(3n-1)(3n-2)\binom{3n}{n}\binom{4n}{n}^2}=24\pi^2\log 2-84\zeta(3).
\end{equation}
\end{theorem}

\begin{theorem}[Conjecture 4.33 of Sun \cite{Sun}]\label{thm:B}
Let $P(n)=77n^3-86n^2+29n-3$.
We have
\begin{equation}\label{eq:B1}
\sum_{n=1}^\infty
\frac{P(n)(-32)^n}{n^3(3n-1)(3n-2)\binom{3n}{n}\binom{4n}{n}^2}
=-6G,
\end{equation}
and
\begin{equation}\label{eq:B2}
\sum_{n=1}^\infty\frac{\bigl(P(n)(4H_{4n-1}^{(2)}-H_{2n-1}^{(2)}-4H_{n-1}^{(2)})-8n+4\bigr)(-32)^{n-1}}{n^3(3n-1)(3n-2)\binom{3n}{n}\binom{4n}{n}^2}=\frac34\beta(4).
\end{equation}
\end{theorem}

\begin{theorem}[Conjecture 5.7 of Sun~{\cite{Sun}}]\label{thm:57}
	Let $P(n)=344n^3-386n^2+115n-9$. We have
\begin{equation}\label{sun57:first}
	\sum_{n=1}^\infty \frac{(-256)^n\left[P(n)(H_{2n-1}-2H_{n-1})
		-\frac{(4n-1)(58n^2+181n-66)}{26n}\right]}{n^2(2n-1)(4n-1)(4n-3)\binom{3n}{n}\binom{6n}{3n}}=\frac{1680}{13}\zeta(3)-32\pi^2\log 2,
\end{equation}
and
\begin{equation}\label{sun57:second}
	\sum_{n=1}^\infty \frac{(-256)^n\left[P(n)(2H_{6n-1}-H_{3n-1}-3H_{n-1})
		-\frac{Q(n)}{13n}\right]}{n^2(2n-1)(4n-1)(4n-3)\binom{3n}{n}\binom{6n}{3n}}=\frac{2464}{13}\zeta(3)-64\pi^2\log 2,
\end{equation}
where
\[
Q(n)=1952n^3-1732n^2+315n+12.
\]
\end{theorem}

\begin{theorem}[Conjecture 5.9 of Sun \cite{Sun}]\label{thm:C}
We have
\begin{equation}\label{eq:C1}
\sum_{n=1}^\infty
\frac{(8n-3)\binom{4n}{2n}}{n(4n-1)9^n\binom{2n}{n}^2}
=\frac{\sqrt3\pi}{18},
\end{equation}
\begin{equation}\label{eq:C2}
\sum_{n=1}^\infty
\frac{\binom{4n}{2n}\bigl((8n-3)(5H_{2n-1}-4H_{n-1})-6\bigr)}{n(4n-1)9^n\binom{2n}{n}^2}
=\frac32K,
\end{equation}
and
\begin{equation}\label{eq:C3}
\sum_{n=1}^\infty
\frac{\binom{4n}{2n}(8n-3)(2H_{2n-1}^{(2)}-5H_{n-1}^{(2)})}{n(4n-1)9^n\binom{2n}{n}^2}
=\frac{\pi^3}{36\sqrt3}.
\end{equation}
\end{theorem}

\begin{theorem}[Conjecture 5.15 and Remark 5.16 of Sun \cite{Sun}]\label{thm:D}
We have
\begin{equation}\label{eq:D1}
\sum_{n=1}^\infty
\frac{8^n}{n^3\binom{2n}{n}^2\binom{3n}{n}}\left((50n-15)H_{n-1}^{(2)}+\frac4n\right)
=\frac{\pi^4}{24},
\end{equation}
and
\begin{equation}\label{eq:D2}
\sum_{n=1}^\infty
\frac{8^n\bigl((10n-3)(H_{2n-1}-H_{n-1})-1\bigr)}{n^3\binom{2n}{n}^2\binom{3n}{n}}
=\frac72\zeta(3).
\end{equation}
\end{theorem}

\begin{theorem}[Conjecture 5.17 and Remark 5.18 of Sun \cite{Sun}]\label{thm:E}
We have
\begin{equation}\label{eq:E1}
\sum_{n=1}^\infty
\frac{64^n}{n^3\binom{2n}{n}^2\binom{3n}{n}}\left((55n-15)H_{n-1}^{(2)}+\frac8n\right)
=\frac83\pi^4,
\end{equation}
and
\begin{equation}\label{eq:E2}
\sum_{n=1}^\infty
\frac{64^{n-1}\bigl((11n-3)(2H_{2n-1}+H_{n-1})-4\bigr)}{n^3\binom{2n}{n}^2\binom{3n}{n}}
=\frac72\zeta(3).
\end{equation}
\end{theorem}

\begin{theorem}[Conjecture 5.25 of Sun \cite{Sun}]\label{thm:F}
Let $P(n)=360n^3+612n^2+230n+15$.
We have
\begin{equation}\label{eq:F1}
\sum_{n=0}^\infty
\frac{P(n)\binom{3n}{n}\binom{6n}{3n}^2}{(3n+1)(3n+2)2^{15n}}
=\frac{32\sqrt2}{\pi},
\end{equation}
\begin{equation}\label{eq:F2}
\sum_{n=0}^\infty
\frac{\binom{3n}{n}\binom{6n}{3n}^2\bigl(P(n)(H_{2n}-H_n)-180n^2+36n+23\bigr)}{(3n+1)(3n+2)2^{15n}}
=48\sqrt2\,\frac{\log 2}{\pi},
\end{equation}
and
\begin{equation}\label{eq:F3}
\sum_{n=0}^\infty
\frac{\binom{3n}{n}\binom{6n}{3n}^2\bigl(P(n)(4H_{6n}-3H_{3n}-H_n)+f(n)\bigr)}{(3n+1)(3n+2)2^{15n}}
=192\sqrt2\,\frac{\log 2}{\pi},
\end{equation}
where
\[
f(n)=\frac{1296n^3+1980n^2+912n+139}{(3n+1)(3n+2)}.
\]
\end{theorem}

\begin{theorem}[Conjecture 5.33(i) of Sun \cite{Sun}]\label{thm:533}
Let $P(n)=1344n^3+944n^2+156n+9$.
We have
\begin{equation}\label{eq:533a}
 \sum_{n=0}^\infty
 \frac{P(n)\binom{2n}{n}^2\binom{4n}{2n}^3}{(2n+1)2^{22n}}
 =\frac{64\sqrt2}{\pi^2},
\end{equation}
\begin{equation}\label{eq:533b}
\begin{aligned}
 &\sum_{n=0}^\infty
 \frac{\binom{2n}{n}^2\binom{4n}{2n}^3}{(2n+1)2^{22n}}
 \left[(3H_{4n}-2H_{2n}-H_n)P(n)+672n^2+404n+34+\frac1{4n+2}\right]\\
 &\hspace{35mm}=\frac{352\sqrt2\log 2}{\pi^2},
\end{aligned}
\end{equation}
and
\begin{equation}\label{eq:533c}
 \sum_{n=0}^\infty
 \frac{\binom{2n}{n}^2\binom{4n}{2n}^3}{(2n+1)2^{22n}}
 \left[(32H_{4n}^{(2)}-8H_{2n}^{(2)}-H_n^{(2)})P(n)+32(12n+5)\right]=\frac{352\sqrt2}{3}.
\end{equation}
\end{theorem}

\endgroup
\section{Illustrative examples}\label{sec:examples}

We give five proofs to illustrate the choices involved in constructing
WZ pairs and extracting coefficients. In Theorem~\ref{thm:427} an
auxiliary difference removes a boundary contribution.
Theorem~\ref{thm:57} combines coefficients from two WZ pairs,
while Theorem~\ref{thm:C} uses a single parameter line.
Theorems~\ref{thm:F} and~\ref{thm:533} combine parameter constraints
with a difference decomposition and a change of indices, respectively.
Section~\ref{sec:verification} gives the computational details for
the remaining eight theorems.

\subsection{Removing nonvanishing boundary contributions}\label{sec:proof-427}
Theorems~\ref{thm:425}--\ref{thm:429} use the same correction.
We give the details for Theorem~\ref{thm:427} and record the other
two specializations in Section~\ref{sec:verification}.
In all three cases, the auxiliary term $H(n,k)=kE(n,k)$ vanishes
at $k=0$, so adding $\Delta_k H$ to the initial summand leaves
$G(n,0)$ unchanged.

\begingroup
\thinmuskip=2mu \medmuskip=2mu \thickmuskip=3mu
\begin{proof}[Proof of Theorem~\ref{thm:427}]
	Substituting
	\[
	[A,B,C,D,K]=[-1,0,1,1,-1],\qquad
	[a_0,b_0,c_0,d_0,k_0]
	=\left[0,0,\frac12,\frac12,0\right],
	\]
	into the WZ seed \texttt{3F2-1}
	\cite[Theorem~2.1, (2.7)]{HouMu},
	setting $m=0$ and replacing $k$ by $-k-1$, we obtain
	{\footnotesize
		\begin{equation*}
			F_0(n,k)=
			\frac{
				\Gamma(a-2n-1-k)
				\Gamma(b-n-1-k)
				\Gamma(a-3n+b-c+1-d)
				\Gamma(c+n+\tfrac12)
				\Gamma(d+n+\tfrac12)
				\Gamma(\tfrac12-c-n)
				\Gamma(\tfrac12-d-n)
			}{
				\Gamma(c-\tfrac12-k)
				\Gamma(d-\tfrac12-k)
				\Gamma(a-2n-d+\tfrac12)
				\Gamma(a-2n-c+\tfrac12)
				\Gamma(b-n-d+\tfrac12)
				\Gamma(b-n-c+\tfrac12)
			}.
		\end{equation*}
	}
	Using the Gamma reflection formula and multiplying by a factor
	independent of $n$ and $k$, we obtain
	{\scriptsize
		\[
		\widetilde F(n,k)=
		\frac{
			16\,4^{2+c+d-2a-2b}
			\Gamma(2n+c-a+\tfrac12)
			\Gamma(2n+d-a+\tfrac12)
			\Gamma(n+c-b+\tfrac12)
			\Gamma(n+d-b+\tfrac12)
			\Gamma(k+\tfrac32-c)
			\Gamma(k+\tfrac32-d)
		}{
			\pi^3
			\Gamma(2n+k+2-a)
			\Gamma(n+k+2-b)
			\Gamma(3n+c+d-a-b)
		}.
		\]
	}
	To eliminate the nonvanishing boundary contribution,
	we set
	\[
	E(n,k)=\frac{\widetilde F(n,k)}{3n+c+d-a-b},
	\qquad
	H(n,k)=kE(n,k).
	\]
	Consequently,
	\begin{align*}
		F(n,k)
		&=\widetilde F(n,k)+\Delta_kH(n,k)\\
		&=(3n+c+d-a-b-k)E(n,k)+(k+1)E(n,k+1).
	\end{align*}
	
Applying Zeilberger's algorithm to $F(n,k)$ in $k$
gives a WZ mate $G(n,k)$ satisfying
$\Delta_nF(n,k)=\Delta_kG(n,k)$.
For fixed $n$, we have
$G(n,k)=O(k^{-3n-1-\operatorname{Re}(c+d-a-b)})$
as $k\to\infty$.
Moreover, for sufficiently large $n$, the Gamma recurrence gives
\[
\left|\frac{E(n,k+1)}{E(n,k)}\right|
\leq\frac{k+1}{k+3},
\qquad
\lim_{n\to\infty}\frac{E(n+1,0)}{E(n,0)}=\frac4{27}.
\]
Hence, by telescoping,
$\sum_{k\geq0}F(n,k)=O((n+1)|E(n,0)|)\to0$
locally uniformly near the expansion center.
Thus both boundary terms vanish, and we obtain
\begin{equation}\label{eq:sum-427}
	\sum_{n=0}^{\infty}G(n,0;a,b,c,d)
	=
	\sum_{k=0}^{\infty}F(0,k;a,b,c,d).
\end{equation}
	
	Comparing
	\[
	G(n,0;1,1,1,1)
	=
	\frac{
		(368n^3+400n^2+118n+9)
		\binom{3n}{n}\binom{4n}{n}^2}
	{(3n+1)(3n+2)4096^n}
	\]
	with the summands in \eqref{eq:427a} and \eqref{eq:427b},
	we choose the expansion center $(a,b,c,d)=(1,1,1,1)$.
	Using the Maple procedure \texttt{FindOperator}, we find
	two suitable coefficient-extraction operators
	\[
	\mathcal L_1=[a-1]+[b-1]+2[c-1],
	\]
	\[
	\mathcal L_2=-2[a-1]-[b-1]-3[c-1].
	\]
	
	Applying $\mathcal L_1$ to both sides of \eqref{eq:sum-427}
	gives
	{\normalsize
		\[
		\mathcal L_1G(n,0)=
		\frac{\binom{3n}{n}\binom{4n}{n}^2}
		{(3n+1)(3n+2)4096^n}
		\bigl[
		(368n^3+400n^2+118n+9)(H_{2n}+H_n)
		-128n^2-136n-31
		\bigr].
		\]
	}
	and
	\[
	\mathcal L_1F(0,k)
	=
	\frac{\Gamma(k+\frac12)^2}
	{\pi\Gamma(k+1)^2}
	\left(
	\frac{16(H_k-H_{2k})}{k+1}
	-\frac{8(2k+1)}{(k+1)^2}
	\right).
	\]
	The sum of $\mathcal L_1F(0,k)$ can be evaluated directly
	by \textit{Mathematica}, giving
	\[
	\sum_{k=0}^{\infty}\mathcal L_1F(0,k)
	=-\frac{64(4\log 2-\log 8)}{\pi}
	=-\frac{64\log 2}{\pi}.
	\]
	This proves \eqref{eq:427a}.
	
	Applying $\mathcal L_2$ to both sides of \eqref{eq:sum-427}
	gives
	{\small
		\[
		\mathcal L_2G(n,0)=
		\frac{\binom{3n}{n}\binom{4n}{n}^2}
		{(3n+1)(3n+2)4096^n}
		\bigl[
		(368n^3+400n^2+118n+9)(2H_{4n}-5H_{2n})
		+192n^2+212n+46
		\bigr].
		\]
	}
	and
	\[
	\mathcal L_2F(0,k)
	=
	\frac{\Gamma(k+\frac12)^2}
	{\pi\Gamma(k+1)^2}
	\left(
	\frac{24(H_{2k}-H_k)}{k+1}
	+\frac{12(2k+1)}{(k+1)^2}
	\right).
	\]
	Similarly, using \textit{Mathematica}, we obtain
	\[
	\sum_{k=0}^{\infty}\mathcal L_2F(0,k)
	=\frac{96(4\log 2-\log 8)}{\pi}
	=\frac{96\log 2}{\pi}.
	\]
	This proves \eqref{eq:427b} and completes the proof of
	Theorem~\ref{thm:427}.
\end{proof}
\endgroup

\subsection{Combining Taylor coefficients from two WZ pairs}\label{sec:proof-57}
The two identities in Theorem~\ref{thm:57} are obtained by
combining Taylor coefficients from two WZ pairs derived from
the Dougall ${}_5F_4$ and Gauss ${}_2F_1$ seeds, respectively.
This illustrates how the joint coefficient extraction method
described in Section~1.2 can be used to match the target summands.

\begin{proof}[Proof of Theorem~\ref{thm:57}]
Substituting the parameter values
\[
[A,B,C,D,K]=[1,-1,0,1,1],\qquad
[a_0,b_0,c_0,d_0,k_0]
=\left[0,\frac12,\frac12,\frac12,0\right]
\]
into the known Dougall ${}_5F_4$ seed\cite{AuSeeds}
and replacing $(b,d,m)$ by $(b+1,d-1,m-1)$, we obtain
\begin{equation*}
	\begin{aligned}
		F_{01}(n,k)
		&=
		\frac{
			(a+3n+2m+2k-2)
			\Gamma(a+2n+m+k-1)
			\Gamma(b+\frac12+m+k)
		}{
			\Gamma(b+\frac32-n)
			\Gamma(c+\frac12)
			\Gamma(d-\frac12+n)
		}\\
		&\quad\times
		\frac{
			\Gamma(c-\frac12+m+k+n)
			\Gamma(d-\frac32+2n+m+k)
			\Gamma(a+2n-b-1-c)
		}{
			\Gamma(m+k+n)
			\Gamma(a+3n-b-\frac32+m+k)
			\Gamma(a+2n-c-\frac12+m+k)
		}\\
		&\quad\times
		\frac{
			\Gamma(a+n-b-d)
			\Gamma(a-c-d+1)
		}{
			\Gamma(a-d+\frac12+m+k+n)
			\Gamma(a+n-b-\frac12-c-d)
		}.
	\end{aligned}
\end{equation*}

Similarly, substituting the parameter values
\[
[A,B,C,K]=[-2,0,2,1],\qquad
[a_0,b_0,c_0,k_0]
=\left[1,1,1,\frac12\right]
\]
into the known Gauss ${}_2F_1$ seed~\cite{AuSeeds}
and replacing $(a,b,c,m)$ by $(a+1,b-1,c-2,m-1)$,
we obtain
\begin{equation*}
	F_{02}(n,k)
	=
	\frac{
		\Gamma(c-3-a+4n)
		\Gamma(c-1-b+2n)
		\Gamma(a+k+m-n+\frac32)
		\Gamma(k+b-\frac12+m+n)
	}{
		\Gamma(b)
		\Gamma(a+2-2n)
		\Gamma(m+\frac12+k+n)
		\Gamma(c-3-a-b+4n)
		\Gamma(c-\frac32+k+m+3n)
	}.
\end{equation*}

To remove the common zero factors of $F_{02}(n,k)$
at $a=b=0$ and simplify the subsequent coefficient
extraction, we normalize the two summands by setting
\[
F_1(n,k)
=
-\frac{8\pi^{3/2}\Gamma(c+\frac12)}
{\cos(\pi b)\Gamma(a-c-d+1)}F_{01}(n,k),
\qquad
F_2(n,k)
=
-\frac{16\pi\Gamma(b)}
{\sin(\pi a)}F_{02}(n,k).
\]
By the Gamma reflection formula, we obtain
{\small
\begin{equation*}
	\begin{aligned}
		F_1(n,k)
		&=
		\frac{
			8\sqrt{\pi}(-1)^n(a+3n+2m+2k-2)
			\Gamma(n-b-\frac12)
			\Gamma(a+2n-b-c-1)
			\Gamma(a+n-b-d)
		}{
			\Gamma(d+n-\frac12)
			\Gamma(a+n-b-c-d-\frac12)
			\Gamma(n+k+m)
		}\\
		&\quad\times
		\frac{
			\Gamma(a+2n+k+m-1)
			\Gamma(b+k+m+\frac12)
			\Gamma(c+n+k+m-\frac12)
			\Gamma(d+2n+k+m-\frac32)
		}{
			\Gamma(a+3n-b+k+m-\frac32)
			\Gamma(a+2n-c+k+m-\frac12)
			\Gamma(a+n-d+k+m+\frac12)
		},
	\end{aligned}
\end{equation*}
}
and
{\footnotesize
\begin{equation*}
	F_2(n,k)
	=
	-\frac{
		16\Gamma(2n-a-1)
		\Gamma(4n+c-a-3)
		\Gamma(2n+c-b-1)
		\Gamma(b-\frac12+k+m+n)
		\Gamma(a+\frac32+k+m-n)
	}{
		\Gamma(n+k+m+\frac12)
		\Gamma(c-3-a-b+4n)
		\Gamma(c-\frac32+k+m+3n)
	}.
\end{equation*}
}
Applying Zeilberger's algorithm to $F_i(n,k)$ by means of the Maple
procedure \texttt{Zeil}, we obtain the corresponding WZ mates
$G_i(n,k)=R_i(n,k)F_i(n,k)$ satisfying
\[
 F_i(n+1,k)-F_i(n,k)=G_i(n,k+1)-G_i(n,k),\qquad i=1,2.
\]
At the origin, the absolute ratios of consecutive terms
in $n$ at $k=0$ tend to $16/27$ for both $F_i$, whereas
those in $k$ are bounded by $(k+\tfrac12)/(k+2)$ and
$(k+\tfrac32)/(k+\tfrac92)$, respectively, for $n\ge2$.
Thus, by the Gamma reflection formula and Stirling's
formula, we have
\[
F_i(n,k)=O\bigl(\rho^n(k+1)^{-5/4}\bigr),\qquad i=1,2,
\]
uniformly in a sufficiently small neighborhood of the
origin, for some $16/27<\rho<1$.
Since $R_i(n,k)=O_n(k+1)$ and $R_i(n,0)$ grows at most
polynomially in $n$, both boundary terms vanish.
Summing the WZ relations over $n\ge1$ and $k\ge0$ gives
\begin{align}
 \sum_{n=1}^\infty G_1(n,0;a,b,c,d,m)
 &=\sum_{k=0}^\infty F_1(1,k;a,b,c,d,m),\label{sun57:a}\\
 \sum_{n=1}^\infty G_2(n,0;a,b,c,m)
 &=\sum_{k=0}^\infty F_2(1,k;a,b,c,m).\label{sun57:b}
\end{align}

Comparing $G_1(n,0)$ and $G_2(n,0)$ with the summands in
\eqref{sun57:first} and \eqref{sun57:second}, we choose the expansion centers
\[
 (a,b,c,d,m)=(0,0,0,0,0),\qquad (a,b,c,m)=(0,0,0,0).
\]
At these points, we have
\[
 G_1(n,0;0,0,0,0,0)=G_2(n,0;0,0,0,0)=B(n)P(n).
\]
Expanding both sides of \eqref{sun57:a} and \eqref{sun57:b} at the
respective centers and using the Maple procedures
\texttt{FindJointOperators} and \texttt{JointWeights}, we obtain
\begin{align*}
 \LL_{11}&=4\log 2\,[1]+\tfrac1{13}\bigl(9[a]+11[b]+9[d]+2[m]\bigr),
 &\LL_{12}&=\tfrac{22}{13}[a],\\
 \LL_{21}&=8\log 2\,[1]+\tfrac1{13}\bigl(-5[a]+17[b]-5[d]+9[m]\bigr),
 &\LL_{22}&=\tfrac8{13}[a].
\end{align*}

For $j=1,2$, we apply $\LL_{j1}$ to both sides of \eqref{sun57:a}
and $\LL_{j2}$ to both sides of \eqref{sun57:b} and add the resulting
identities. The above estimate justifies termwise coefficient extraction.
Using \texttt{ApplyJointOperator} and the recurrence relations for
harmonic numbers, we obtain
\begin{align*}
 \LL_{11}G_1(n,0)+\LL_{12}G_2(n,0)
 &=B(n)\biggl[P(n)(H_{2n-1}-2H_{n-1})\\
 &\hspace{13mm}{}-\frac{(4n-1)(58n^2+181n-66)}{26n}\biggr],\\
 \LL_{21}G_1(n,0)+\LL_{22}G_2(n,0)
 &=B(n)\biggl[P(n)(2H_{6n-1}-H_{3n-1}-3H_{n-1})
 -\frac{Q(n)}{13n}\biggr].
\end{align*}
These are precisely the summands on the left-hand sides of
\eqref{sun57:first} and \eqref{sun57:second}, respectively.
On the other hand, we have
\begin{align*}
 \LL_{11}F_1(1,k)+\LL_{12}F_2(1,k)
 &=\frac{128H_k}{(2k+1)^2}-\frac{4480H_{2k}}{13(2k+1)^2}
 +\frac{64}{(2k+1)^3},\\
 \LL_{21}F_1(1,k)+\LL_{22}F_2(1,k)
 &=\frac{256H_k}{(2k+1)^2}-\frac{6016H_{2k}}{13(2k+1)^2}
 -\frac{64}{(2k+1)^3}.
\end{align*}
By Borwein and Bradley~\cite[(1.2) and (1.5)]{BB57},
\[
 \sum_{r=1}^\infty\frac{H_{r-1}}{r^2}=\zeta(3),\qquad
 \sum_{r=1}^\infty\frac{(-1)^rH_{r-1}}{r^2}=\tfrac18\zeta(3).
\]
Taking half the difference selects the odd indices and gives
\[
 \sum_{k=0}^\infty\frac{H_{2k}}{(2k+1)^2}=\tfrac7{16}\zeta(3).
\]
Since $\sum_{\ell=1}^k(2\ell-1)^{-1}=H_{2k}-\hh H_k$, the evaluation
$T_{1,2}=8t(2,1)$ in Xu and Wang~\cite[Example 2.1]{XW57} yields
\[
 \sum_{k=0}^\infty\frac{H_{2k}-\hh H_k}{(2k+1)^2}
 =t(2,1)=-\tfrac7{16}\zeta(3)+\tfrac{\pi^2}{8}\log 2.
\]
Hence
\[
 \sum_{k=0}^\infty\frac{H_k}{(2k+1)^2}
 =\tfrac74\zeta(3)-\tfrac{\pi^2}{4}\log 2,\qquad
 \sum_{k=0}^\infty\frac1{(2k+1)^3}=\tfrac78\zeta(3).
\]
Consequently,
\begin{align*}
 \sum_{k=0}^\infty\bigl(\LL_{11}F_1(1,k)+\LL_{12}F_2(1,k)\bigr)
 &=\frac{1680}{13}\zeta(3)-32\pi^2\log 2,\\
 \sum_{k=0}^\infty\bigl(\LL_{21}F_1(1,k)+\LL_{22}F_2(1,k)\bigr)
 &=\frac{2464}{13}\zeta(3)-64\pi^2\log 2.
\end{align*}
This proves \eqref{sun57:first} and \eqref{sun57:second}.
\end{proof}

\subsection{Parameter normalization and coefficient extraction}\label{sec:proof-C}
The three identities in Theorem~\ref{thm:C} arise from the constant,
linear and quadratic terms of one parametric identity. For the last
one, the choice of operator allows us to sum along the line
$a=-1-m$, $b=-1$ before extracting the quadratic coefficient.

\begin{proof}[Proof of Theorem~\ref{thm:C}]
	Substituting the parameter values
	\[
	[A,B,K]=[-1,-2,1],
	\qquad
	[a_0,b_0,k_0]=[1,\tfrac12,\tfrac12],
	\]
	into the known WZ seed \texttt{seed4} \cite{AuSeeds}, we obtain
	{\small
		\begin{equation*}
			F_0(n,k)=
			\frac{
				3^{\tfrac12+b-2n}(a+2k+2m+n+2)
				\Gamma(\tfrac32+a+k+m)
				\Gamma(3a-2b+n+2)
				\Gamma(b+3k+3m+n+2)
			}{
				\Gamma(\tfrac12+b-2n)
				\Gamma(a+\tfrac12-b+n)
				\Gamma(\tfrac32+k+m+n)
				\Gamma(3a-b+3m+3k+2n+5)
			}.
		\end{equation*}
	}
	To simplify the subsequent coefficient extraction, we set
	\[
	F(n,k)=-\frac{\pi\sqrt{3}}{2}
	\cos^2(\pi(a+1))F_0(n,k).
	\]
	Applying Zeilberger's algorithm to $F(n,k)$ yields the
	corresponding WZ mate $G(n,k)$. Summing the WZ relation and
	verifying the boundary conditions, we obtain
	\begin{equation}\label{eq:sum-C}
		\sum_{n=1}^{\infty}G(n-1,0;a,b,m)
		=\sum_{k=0}^{\infty}F(0,k;a,b,m).
	\end{equation}
	
	Substituting $(a,b,m)=(-1,-1,0)$ into \eqref{eq:sum-C} gives
	\[
	\sum_{n=1}^{\infty}
	\frac{(8n-3)\binom{4n}{2n}}
	{9^n n(4n-1)\binom{2n}{n}^2}
	=
	\sum_{k=0}^{\infty}
	\frac{1}{2(3k+1)(3k+2)}
	=\frac{\pi\sqrt{3}}{18},
	\]
	where the last equality follows from the diGamma reflection formula.
	This proves \eqref{eq:C1}.
	
	We use the same expansion center $(a,b,m)=(-1,-1,0)$
	and apply \texttt{FindOperator} to $G(n-1,0)$ to obtain
	two suitable coefficient-extraction operators:
	\[
	\mathcal L_1=-[m],
	\qquad
	\mathcal L_2=\frac12
	\bigl([(a+1)^2]+[m^2]-[(a+1)m]\bigr).
	\]
	Applying $\mathcal L_1$ to both sides of \eqref{eq:sum-C} gives
	\begin{align*}
		\mathcal L_1G(n-1,0)
		&=
		-\frac{\binom{4n}{2n}
			\bigl[2n(8n-3)(4H_n-5H_{2n})-3(4n-3)\bigr]}
		{2\cdot9^n n^2(4n-1)\binom{2n}{n}^2},\\
		\mathcal L_1F(0,k)
		&=
		\frac{9(2k+1)}{2(3k+1)^2(3k+2)^2}.
	\end{align*}
	Using the recurrence relations for harmonic numbers, we see that
	the sum of $\mathcal L_1G(n-1,0)$ reduces to the left-hand side
	of \eqref{eq:C2}. On the other hand,
	\[
	\sum_{k=0}^{\infty}\mathcal L_1F(0,k)
	=\frac32\sum_{k=0}^{\infty}
	\left(\frac{1}{(3k+1)^2}-\frac{1}{(3k+2)^2}\right)
	=\frac32K.
	\]
	This proves \eqref{eq:C2}.
	
	Applying $\mathcal L_2$ to both sides of \eqref{eq:sum-C} gives
{\normalsize
	\begin{align*}
		\mathcal L_2G(n-1,0)
		&=
		-\frac{(8n-3)\binom{4n}{2n}
			\bigl[2n^2(5H_n^{(2)}-2H_{2n}^{(2)})-9\bigr]}
		{2\cdot9^n n^3(4n-1)\binom{2n}{n}^2},\\
		\mathcal L_2F(0,k)
		&=
		\frac{
			\left(H_k-2H_{2k}+3H_{3k}-\frac{1}{2k+1}\right)^2
			-H_k^{(2)}+4H_{2k}^{(2)}-9H_{3k}^{(2)}
			+\frac{3}{(2k+1)^2}
		}{8(3k+1)(3k+2)}.
	\end{align*}
}
	Using the recurrence relation
	$H_n^{(2)}=H_{n-1}^{(2)}+1/n^2$, we see that the sum of
	$\mathcal L_2G(n-1,0)$ reduces to the left-hand side of
	\eqref{eq:C3}. As shown in
	Appendix~\ref{app:auxiliary-summation}, we have
	\[
	\sum_{k=0}^{\infty}\mathcal L_2F(0,k)
	=\frac{\pi^3}{36\sqrt{3}}.
	\]
	This proves \eqref{eq:C3}.
\end{proof}

\subsection{Difference decomposition and parameter constraints}
\label{sec:proof-F}
In Section~\ref{sec:proof-427}, the auxiliary term vanishes on
the entire edge $k=0$. Here it suffices to make its contribution
at the origin vanish. The two operators below involve only the
central value and derivatives in the directions $(1,0,0)$ and
$(0,-1,1)$, both tangent to the plane $1+c+m=0$.
In the second operator $[c]$ abbreviates $[c+1]$ at $c=-1$.

\begin{proof}[Proof of Theorem~\ref{thm:F}]
Substituting
\[
[A,C,K]=[-3,-2,3],
\qquad
[a_0,c_0,k_0]=[\tfrac12,1,1],
\]
into the known seed \texttt{seed1} \cite{AuSeeds}, we obtain
\begin{equation*}
	F
	=
	\frac{
		2^{-7/2+a-5n-2k-2m-2c}\Gamma\left(\frac52+a+3n+2k+2m\right)\Gamma\left(\frac12-a-n+2c\right)
	}{
		\Gamma\left(a+\frac12-3n\right)
		\Gamma(c-a+n)\Gamma(2+c+k+m+n)
		\Gamma(2+k+m+3n)
	}.
\end{equation*}
We set
\begin{align*}
	E(n, k)
	&=
	\frac{4(3n+k+1+m)}
	{\left(3n-\frac{3}{2}-a\right)
		\left(3n-\frac{1}{2}-a\right)}
	F(n,k),\\
	H(n, k)
	&=(n+k+1+c+m)E(n,k).
\end{align*}
Using the Gamma recurrence formula to simplify
$E(n,k+1)/E(n,k)$, we obtain
\begin{equation*}
	F(n,k)
	=(n+c-a-1)E(n,k)+\Delta_k H(n,k).
\end{equation*}

Set
\[
A(n,k)=(n+c-a-1)E(n,k).
\]
Applying Zeilberger's algorithm to $A(n,k)$
gives $Q(n,k)$ such that
\begin{equation*}
	\Delta_n A(n,k)=\Delta_k Q(n,k).
\end{equation*}

Since
\[
\Delta_n\Delta_k H(n,k)
=\Delta_k\Delta_n H(n,k),
\]
we have
\begin{align*}
	\Delta_n F(n,k)
	&=\Delta_n A(n,k)+\Delta_n\Delta_k H(n,k)\\
	&=\Delta_k Q(n,k)+\Delta_k\Delta_n H(n,k)\\
	&=\Delta_k\bigl(Q(n,k)+\Delta_n H(n,k)\bigr).
\end{align*}
Thus, a companion term for the original $F(n,k)$ is
\begin{equation*}
	G(n,k)=Q(n,k)+\Delta_n H(n,k).
\end{equation*}

This decomposition separates the difference part of $G(n,0)$,
which can be summed independently.
After verifying that the two boundary terms of the WZ pair
$(F,G)$ vanish, we obtain
\begin{equation*}
	\sum_{n=0}^{\infty}G(n,0)
	=\sum_{k=0}^{\infty}F(0,k).
\end{equation*}
Moreover, since
\begin{equation*}
	\lim_{N\to\infty}H(N,0)=0
\end{equation*}
we obtain
\begin{align*}
	\sum_{n=0}^{\infty}G(n,0)
	&=
	\sum_{n=0}^{\infty}Q(n,0)
	+\sum_{n=0}^{\infty}
	\bigl(H(n+1,0)-H(n,0)\bigr)\\
	&=
	\sum_{n=0}^{\infty}Q(n,0)-H(0,0).
\end{align*}
Consequently,
\begin{equation*}
	\sum_{n=0}^{\infty}Q(n,0)
	=\sum_{k=0}^{\infty}F(0,k)+H(0,0).
\end{equation*}

Note that
\[
H(0,0)=(1+c+m)E(0,0).
\]
Therefore, on the parameter plane $c+m+1=0$,
\begin{equation*}
	\sum_{n=0}^{\infty}Q(n,0;a,c,m)
	=\sum_{k=0}^{\infty}F(0,k;a,c,m).
\end{equation*}
Substituting $(a,c,m)=(-2,-1,0)$ into the preceding identity gives
{\normalsize
	\begin{equation*}
		\sum_{n=0}^{\infty}
		\frac{\sqrt{2\pi}\binom{3n}{n}\binom{6n}{3n}^{2}
			(360n^3+612n^2+230n+15)}
		{2^{15n+8}(3n+2)(3n+1)}
		=
		\sum_{k=0}^{\infty}
		\frac{2^{-7/2-2k}
			\Gamma\left(\frac12+2k\right)\Gamma\left(\frac12\right)}
		{\Gamma\left(-\frac32\right)\Gamma(1)\Gamma(k+1)\Gamma(k+2)}.
	\end{equation*}
}
The series on the right can be evaluated directly in Maple and
has value $\frac{1}{4\sqrt{\pi}}$. Thus, \eqref{eq:F1} follows.

We use the same expansion center $(a,c,m)=(-2,-1,0)$ and apply
\texttt{FindOperator} to $Q(n,0)$ to find two suitable
coefficient-extraction operators:
\[
\begin{aligned}
	&\mathcal{L}_1=\frac{192\sqrt{2}\log 2}{\sqrt{\pi}} [1] - \frac{64\sqrt{2}}{\sqrt{\pi}} [a+2],
	\\[3mm]
	&\mathcal{L}_2=\frac{768\sqrt{2}\log 2}{\sqrt{\pi}} [1] - \frac{256\sqrt{2}}{\sqrt{\pi}} [a+2] -\frac{128\sqrt{2}}{\sqrt{\pi}} [c+1] + \frac{128\sqrt{2}}{\sqrt{\pi}} [m].
\end{aligned}
\]
Applying $\mathcal{L}_1$ to both sides gives
{\small
	\begin{equation*}
		\mathcal{L}_1Q(n,0)
		=
		-\frac{\binom{6n}{3n}\binom{6n}{n}\binom{5n}{2n}}
		{2^{15n}(3n+1)(3n+2)}\times
		\left[
		(360n^3+612n^2+230n+15)(H_n-H_{2n})
		+180n^2-36n-23
		\right].
	\end{equation*}
}
\[
\mathcal{L}_1 F(0,k) = \frac{2 \binom{4k}{k} \binom{3k}{k} \left(\frac{1}{64}\right)^k (3H_{2k} - 6H_{4k} + 8)}{k+1}
\]
Using the harmonic-number recurrence relations, the sum of $\mathcal{L}_1Q(n,0)$ reduces to the left-hand side of \eqref{eq:F2}. The sum of $\mathcal{L}_1F(0,k)$ can be evaluated by Mathematica and equals $48\sqrt{2}\,\frac{\log 2}{\pi}$.
This proves \eqref{eq:F2}.
Applying $\mathcal{L}_2$ to both sides gives
{\normalsize
	\[
	\begin{aligned}
		\mathcal{L}_2Q(n,0)
		={}&-\frac{\binom{6n}{3n}\binom{6n}{n}\binom{5n}{2n}}
		{2^{15n}(3n+1)^2(3n+2)^2}
		\Bigl[(3240n^5+8748n^4+8298n^3+3429n^2+595n+30)\\
		&\qquad\times(H_n+3H_{3n}-4H_{6n})
		-(1296n^3+1980n^2+912n+139)\Bigr].
	\end{aligned}
	\]
}
\[
\mathcal{L}_2 F(0,k) =-\frac{4 \binom{4k}{k} \binom{3k}{k} 64^{-k} [3(k+1)H_k - 16k - 13]}{(k+1)^2}
\]
Similarly, simplifying the harmonic numbers and
evaluating the right-hand series in Mathematica gives
$192\sqrt2\log 2/\pi$, proving \eqref{eq:F3}.
\end{proof}

\subsection{Index transformations and reconstruction of WZ pairs}
\label{sec:proof-533}
In Theorem~\ref{thm:F}, the parameter constraint eliminates the
contribution of a difference after summation. In Theorem~\ref{thm:533},
the substitution $n\mapsto n+2k$ preserves the summand at $k=0$
term by term. The two linear constraints enter later, when we
evaluate the other side of the identity. Symmetry in $b$ and $d$
then allows the second-order operator to act within this plane.

\begin{proof}[Proof of Theorem~\ref{thm:533}]
Substituting
\[
 [A,B,D,K]=[-2,-1,-1,1],\qquad
 [a_0,b_0,d_0,k_0]=\left[\tfrac34,\tfrac14,\tfrac14,0\right]
\]
into the known WZ seed \texttt{Seed9} \cite[p.~8]{AuSeeds}, we obtain
\begin{equation*}
\begin{aligned}
 F_0(n,k)
 &={}(-1)^{d-n+\frac14}2^{4a-4n+2-2b-2d}
       (a+\tfrac34+2m+2k)\\
 &\quad\times
 \frac{\Gamma(1+a-b-n,a+\frac34+m+k-n,1+2a-b-d+m+k-n)}
 {\Gamma(b+\frac14-n,d+\frac14-n,n+d-a,2n-1-2a+b+d)}\\
 &\quad\times
 \frac{\Gamma(n+b+\frac14+2m+2k,n+d+\frac14+2m+2k)}
 {\Gamma(1+n+m+k,n+\frac34-a+b+d+m+k)}\\
 &\quad\times
 \frac{\Gamma(n+\frac14-2a+2b+d,n+\frac14-2a+b+2d)}
 {\Gamma(2a-n+\frac94-b+2m+2k,2a-n+\frac94-d+2m+2k)},
\end{aligned}
\end{equation*}
where $\Gamma(x_1,\ldots,x_r)=\prod_{i=1}^r\Gamma(x_i)$.

To remove the singularities of $F_0(n,k)$ at the origin,
we apply Euler's reflection formula. For example,
\[
\Gamma(1+2a-b-d+m+k-n)
=
\frac{(-1)^{n-k}\pi}
{\sin(\pi(1+2a-b-d+m))
	\Gamma(n-k-2a+b+d-m)}.
\]
Applying the same formula to
\[
\Gamma(1+a-b-n),\quad
\Gamma(a+\tfrac34+m+k-n),\quad
\Gamma(b+\tfrac14-n),\quad
\Gamma(d+\tfrac14-n),
\]
and collecting the factors independent of $n$ and $k$,
we obtain the common factor
\[
\frac{
	(-1)^{d+\frac14}2^{4a+2-2b-2d}\pi
	\sin\bigl(\pi(b+\frac14)\bigr)
	\sin\bigl(\pi(d+\frac14)\bigr)}
{
	\sin\bigl(\pi(b-a)\bigr)
	\sin\bigl(\pi(a+\frac34+m)\bigr)
	\sin\bigl(\pi(1+2a-b-d+m)\bigr)}.
\]

Since this factor is independent of $n$ and $k$,
it can be removed without affecting the WZ relation.
To match the summands in \eqref{eq:533a}--\eqref{eq:533c}
through Taylor coefficient extraction, we further
multiply the resulting expression by
\[
-\frac{512\sqrt{2}\,2^{9m}}{\pi}
\cos\bigl(\pi(b-d)\bigr)
\Gamma\left(1+\frac{b-d}{2},
1-\frac{b-d}{2}\right).
\]
Consequently, we obtain
\begin{equation}\label{eq:533FF}
	\begin{aligned}
		\widetilde F(n,k)
		&=-\frac{512\sqrt2\,2^{9m}}{\pi16^n}
		\cos\bigl(\pi(b-d)\bigr)
		(a+\tfrac34+2m+2k)
		\Gamma\left(1+\frac{b-d}{2},1-\frac{b-d}{2}\right)\\
		&\quad\times
		\frac{\Gamma(n+\frac34-b,n+\frac34-d,
			n+\frac14-2a+2b+d,n+\frac14-2a+b+2d)}
		{\Gamma(n+b-a,n+d-a,2n-1-2a+b+d)}\\
		&\quad\times
		\frac{\Gamma(n+2k+\frac14+b+2m,
			n+2k+\frac14+d+2m)}
		{\Gamma(n+k+1+m,n+k+\frac34-a+b+d+m)}\\
		&\quad\times
		\frac{1}{\Gamma(n-k+\frac14-a-m,
			n-k-2a+b+d-m)}\\
		&\quad\times
		\frac{1}{\Gamma(2k-n+\frac94+2a-b+2m,
			2k-n+\frac94+2a-d+2m)}.
	\end{aligned}
\end{equation}
Applying Zeilberger's algorithm to $\widetilde F(n,k)$
gives a WZ mate
$\widetilde G(n,k)=R(n,k)\widetilde F(n,k)$ satisfying
\[
\Delta_n\widetilde F(n,k)
=\Delta_k\widetilde G(n,k).
\]
To express the rational certificate $R(n,k)$ in factored
form, we put
{\normalsize
	\begin{align*}
		M(n, k; m, b, d)
		={}&(4n+1)P(n)
		+(10752n^3+7680n^2+1568n+96)m\\
		&+(7680n^2+3584n+352)m^2
		+(2304n+512)m^3+256m^4\\
		&-\big[384n^2+256n+40
		+(384n+128)m+128m^2\big](b-d)^2\\
		&+16(b-d)^4-16k(4k+2m-1)\\
		&\quad\times\big[8m^2+48mn+12m+48n^2
		+32n+4(b-d)^2+3\big],\\
		\widehat M(n,k)
		={}&M\left(n-2a+\tfrac32(b+d),
		k+m+\tfrac{b+d}{2};
		2(a-b-d),b,d\right).
	\end{align*}
}
Then
{\normalsize
	\[
	\begin{aligned}
		R(n, k)
		&=-\frac{\widehat M(n,k)}
		{4096(a+\frac34+2m+2k)(n+b-a)(n+d-a)}\\
		&\quad\times
		\frac{(2k-n+\frac14+2a-b+2m)_2
			(2k-n+\frac14+2a-d+2m)_2}
		{(2n-1-2a+b+d)_3
			(n-k+\frac14-a-m)(n-k-2a+b+d-m)}.
	\end{aligned}
	\]
}

To simplify $\widetilde G(n,0)$ for coefficient extraction,
we use the Gamma recurrence and reflection formulas
together with the identity
\[
\begin{aligned}
	&2\sin\bigl(\pi(\tfrac14+2a-b+2m)\bigr)
	\sin\bigl(\pi(\tfrac14+2a-d+2m)\bigr)\\
	&\qquad=
	\cos\bigl(\pi(b-d)\bigr)
	+\sin\bigl(\pi(4a-b-d+4m)\bigr).
\end{aligned}
\]
After cancellation of the removable singularities, we obtain
{\normalsize
	\[
	\begin{aligned}
		\widetilde G(n,0;a,b,d,m)
		&=
		\frac{\sqrt2\,2^{9m}\widehat M(n,0)}
		{\pi^3 16^{n+1}}
		\cos\bigl(\pi(b-d)\bigr)
		\Gamma\left(1+\frac{b-d}{2},
		1-\frac{b-d}{2}\right)\\
		&\quad\times
		\bigl[\cos\bigl(\pi(b-d)\bigr)
		+\sin\bigl(\pi(4a-b-d+4m)\bigr)\bigr]\\
		&\quad\times
		\frac{\Gamma(n+\frac34-b,n+\frac34-d,
			n+\frac14-2a+2b+d,n+\frac14-2a+b+2d)}
		{\Gamma(n+1+b-a,n+1+d-a,2n+2-2a+b+d)}\\
		&\quad\times
		\frac{\Gamma(n+\frac14+b+2m,n+\frac14+d+2m)}
		{\Gamma(n+1+m,n+\frac34-a+b+d+m)}\\
		&\quad\times
		\frac{\Gamma(n+\frac34-2a+b-2m,
			n+\frac34-2a+d-2m)}
		{\Gamma(n+\frac54-a-m,n+1-2a+b+d-m)}.
	\end{aligned}
	\]
}
This expression is holomorphic near the origin and
symmetric in $b$ and $d$.

To ensure that both boundary terms vanish while preserving
$\widetilde G(n,0)$, we apply the index transformation
$n\mapsto n+2k$ and define
\begin{equation}\label{eq:533pair}
	\begin{aligned}
		F(n,k)&=\widetilde F(n+2k+2,k)
		+\widetilde G(n+2k+1,k)
		+\widetilde G(n+2k,k),\\
		G(n,k)&=\widetilde G(n+2k,k).
	\end{aligned}
\end{equation}
By the auxiliary WZ relation, we have
\begin{align*}
	\Delta_nF(n,k)
	&=\Delta_n\widetilde F(n+2k+2,k)
	+\widetilde G(n+2k+2,k)-\widetilde G(n+2k,k)\\
	&=\widetilde G(n+2k+2,k+1)-\widetilde G(n+2k,k)\\
	&=\Delta_kG(n,k).
\end{align*}
Thus $(F,G)$ is a WZ pair with
$G(n,0)=\widetilde G(n,0)$.

Since $k/(n+2k+i)\leq 1/2$ for $i=0,1,2$ whenever
the denominator is positive, Stirling's formula and
the Gamma reflection formula yield
\[
|F(n,k)|+|G(n,k)|
=O\left((n+2k+1)^r
\left(\frac4{27}\right)^{n+2k}\right)
\]
for some nonnegative integer $r$, locally uniformly
in $(a,b,d,m)$ near the origin.
Hence both boundary terms vanish, and summing the
WZ relation gives
\begin{equation}\label{eq:sum533}
	\sum_{n=0}^{\infty}G(n,0;a,b,d,m)
	=
	\sum_{k=0}^{\infty}F(0,k;a,b,d,m).
\end{equation}

To evaluate the right-hand side of \eqref{eq:sum533},
we restrict the parameters to the plane
\begin{equation}\label{eq:533plane}
	2a+3m=0,\qquad b+d+2m=0.
\end{equation}

\begin{lemma}[Evaluation of the parameterized series
	by the discrete Laplace method]\label{lem:533}
	For $(a,b,d,m)$ sufficiently close to the origin
	and satisfying \eqref{eq:533plane}, we have
	\[
	\sum_{k=0}^{\infty}F(0,k;a,b,d,m)
	=\frac{64\sqrt2\,2^{11m}}{\pi^2}
	\cos\bigl(\pi(b-d)\bigr)
	\Gamma\left(1+\frac{b-d}{2},
	1-\frac{b-d}{2}\right).
	\]
\end{lemma}

\begin{proof}[Proof of Lemma~\ref{lem:533}]
	Since $2a-b-d+m=0$, the factors $1/\Gamma(n-k)$
	and $1/\Gamma(n-k+1)$ imply that
	\[
	\widetilde F(n,k)=0\quad(k\geq n),
	\qquad
	\widetilde G(n,k)=0\quad(k>n).
	\]
	Put
	\[
	S_N=\sum_{k=\lceil N/2\rceil}^{N-1}\widetilde F(N,k).
	\]
	Adding the auxiliary WZ relations at $n=2N$ and $n=2N+1$,
	summing over $N\leq k\leq2N+1$ and using
	\eqref{eq:533pair}, we obtain
	$F(0,N)=S_{2N}-S_{2N+2}$.
	Hence
	\[
	\sum_{k=0}^{N-1}F(0,k)=-S_{2N}.
	\]
	
	We evaluate $S_N$ by the discrete Laplace method.
	For $0\leq x\leq1$, put
	\[
	\begin{aligned}
		\phi(x)
		={}&-\log64+2(1+2x)\log(1+2x)
		-2(2x-1)\log|2x-1|\\
		&-2(1-x)\log(1-x)-2(1+x)\log(1+x),
	\end{aligned}
	\]
	where $0\log0=0$.
	Stirling's formula and the Gamma reflection formula give
	\[
	|\widetilde F(N,k)|+|\widetilde G(N,k)|
	=O\left((N+1)^r e^{N\phi(k/N)}\right),
	\qquad 0\leq k\leq N,
	\]
	for some nonnegative integer $r$, locally uniformly
	near the origin even before imposing \eqref{eq:533plane}.
	For $0<x<1$ with $x\ne1/2$, we have
	\[
	\phi'(x)=2\log
	\frac{(1+2x)^2(1-x)}
	{(2x-1)^2(1+x)}.
	\]
	It follows that $\phi$ attains its unique maximum
	at $x_*=\sqrt3/2$, with
	\[
	\phi(x_*)=0,\qquad \phi''(x_*)=-24,\qquad
	\max_{0\leq x\leq1/2}\phi(x)=\log(4/27).
	\]
	The last equality also yields the boundary estimate
	used above.
	
	Under \eqref{eq:533plane}, applying Stirling's formula
	to \eqref{eq:533FF} with $x=k/N$ gives
	\[
	\widetilde F(N,k)
	=C\,\frac{e^{N\phi(x)}}{(2\pi)^{3/2}\sqrt N}
	A(x)\bigl(1+O(N^{-1})\bigr)
	\]
	uniformly on compact subintervals of $(1/2,1)$, where
	\[
	\begin{aligned}
		C&=-\frac{512\sqrt2\,2^{9m}}{\pi}
		\cos\bigl(\pi(b-d)\bigr)
		\Gamma\left(1+\frac{b-d}{2},1-\frac{b-d}{2}\right),\\
		A(x)&=
		\frac{2^{3/2-m}\,2x(1+2x)^{2m-1/2}
			(1-x)^{3/4-m/2}}
		{(1+x)^{3/4+3m/2}(2x-1)^{7/2}}.
	\end{aligned}
	\]
	In particular, $A(x_*)=\sqrt{24}\,2^{2m}/4$.
	
	Since $\phi(x)\leq-c(x-x_*)^2$ on $[1/2,1]$
	for some $c>0$, the contribution from
	$|k-Nx_*|>N^{3/5}$ is
	$O(N^{r+1}e^{-cN^{1/5}})=o(1)$.
	In the remaining range, Taylor's formula gives
	\[
	N\phi(k/N)
	=-\frac{12}{N}(k-Nx_*)^2+O(N^{-1/5}).
	\]
	Thus, by the Gaussian integral,
	\begin{equation*}
		\lim_{N\to\infty}S_N=\frac{CA(x_*)}{(2\pi)^{3/2}}
		\int_{-\infty}^{\infty}e^{-12y^2}\,dy=-\frac{64\sqrt2\,2^{11m}}{\pi^2}
		\cos\bigl(\pi(b-d)\bigr)
		\Gamma\left(1+\frac{b-d}{2},1-\frac{b-d}{2}\right).
	\end{equation*}
	Taking the even subsequence completes the proof.
\end{proof}

Combining \eqref{eq:sum533} with Lemma~\ref{lem:533},
we obtain
\begin{equation}\label{eq:533master}
	\sum_{n=0}^{\infty}G(n,0;a,b,d,m)
	=
	\frac{64\sqrt2\,2^{11m}}{\pi^2}
	\cos\bigl(\pi(b-d)\bigr)
	\Gamma\left(1+\frac{b-d}{2},
	1-\frac{b-d}{2}\right).
\end{equation}

Using the reflection and duplication formulas and substituting
$(a,b,d,m)=(0,0,0,0)$ into \eqref{eq:533master}, we obtain
\[
 \sum_{n=0}^\infty
 \frac{(1344n^3+944n^2+156n+9)\binom{2n}{n}^2\binom{4n}{2n}^3}
 {(2n+1)2^{22n}}=\frac{64\sqrt2}{\pi^2}.
\]
Thus, \eqref{eq:533a} follows.

We use the same expansion center $(a,b,d,m)=(0,0,0,0)$ and apply
\texttt{FindOperator} to $G(n,0)$ to find two suitable
coefficient-extraction operators
\[
 \mathcal L_1=-\frac34[a]-[b]+\frac12[m],
 \qquad
 \mathcal L_2=-2[b^2]+[bd].
\]
By symmetry in $b$ and $d$, $\mathcal L_2$ acts as
$-[b^2]+[bd]-[d^2]$. Thus both operators correspond
to derivatives along directions in the parameter plane
\eqref{eq:533plane} and can be applied to
\eqref{eq:533master}.

Applying \texttt{ApplyOperator} from our Maple package
\texttt{HyperTaylor} to $G(n,0)$ and simplifying
the resulting expressions using the recurrence relations
for harmonic numbers, we obtain
{\footnotesize
\begin{align*}
	\mathcal L_1 G(n,0)
	&=\frac{\binom{2n}{n}^2\binom{4n}{2n}^3}
	{(2n+1)2^{22n}}
	\bigg[(3H_{4n}-2H_{2n}-H_n)(1344n^3+944n^2+156n+9)+672n^2+404n+34
	+\frac1{4n+2}\bigg],\\
	\mathcal L_2 G(n,0)
	&=\frac{\binom{2n}{n}^2\binom{4n}{2n}^3}
	{(2n+1)2^{22n}}
	\big[(32H_{4n}^{(2)}-8H_{2n}^{(2)}
	-H_n^{(2)})(1344n^3+944n^2+156n+9)+32(12n+5)\big].
\end{align*}
}
Applying the same operators to the closed form
on the right-hand side of \eqref{eq:533master} gives
\[
\mathcal L_1\sum_{k=0}^{\infty}F(0,k)
=\frac{352\sqrt2\log 2}{\pi^2},
\qquad
\mathcal L_2\sum_{k=0}^{\infty}F(0,k)
=\frac{352\sqrt2}{3}.
\]
This completes the proofs of
\eqref{eq:533b} and \eqref{eq:533c}.
\end{proof}

\section{Further applications and symbolic verification}
\label{sec:verification}

\begingroup
\setlength{\abovedisplayskip}{5pt}
\setlength{\belowdisplayskip}{5pt}

For the remaining eight theorems, we summarize the seed
transformations and coefficient-extraction operators.
The detailed computations are provided in the accompanying
Maple worksheet \texttt{Binomial Series WZ.mw} and
Mathematica notebook \texttt{Binomial Series WZ.nb}.

\subsection{Transformations of the WZ seeds}

We group the theorems according to the WZ seeds used.

\smallskip
\noindent\textit{(i) The seed \texttt{Seed1}.}
For Theorems~\ref{thm:421}, \ref{thm:423},
\ref{thm:B} and~\ref{thm:D}, we specialize
\texttt{Seed1} \cite{AuSeeds} as follows:
\begin{center}
	\small
	\renewcommand{\arraystretch}{1.2}
	\begin{tabular}{@{}ccc@{}}
		\hline
		Theorem & $[A,C,K]$ & $[a_0,c_0,k_0]$\\
		\hline
		\ref{thm:421} & $[-1,1,1]$  & $[0,0,0]$\\
		\ref{thm:423} & $[-1,1,2]$  & $[0,0,0]$\\
		\ref{thm:B}   & $[-1,0,2]$  & $[1,1,\tfrac12]$\\
		\ref{thm:D}   & $[-1,0,-1]$ & $[0,0,0]$\\
		\hline
	\end{tabular}
\end{center}

For Theorems~\ref{thm:421} and~\ref{thm:423},
let $F_0(n,k)$ denote the respective seed specializations.
For $n\geq1$, we set
{\normalsize
	\begin{align*}
		\text{Theorem~\ref{thm:421}}\quad
		&F(n,k)=
		-\frac{12\pi^{3/2}2^{a+2m}}{\sin(\pi a)}
		F_0(n-1,k;a,c+1,m+1),\\[4pt]
		\text{Theorem~\ref{thm:423}}\quad
		&F(n,k)=
		-\frac{12\pi^{3/2}2^{2c+2m}}{\sin(\pi a)}
		F_0(n,k;a+1,c,m-1).
	\end{align*}
}
The resulting terms are simplified using the Gamma
reflection and duplication formulas.

For Theorem~\ref{thm:B}, we remove the apparent
singularities at $(a,c,m)=(-1,0,0)$ by setting
\[
F(n,k)=\frac{F_0(n,k)}{F_0(0,0)}.
\]

For Theorem~\ref{thm:D}, replacing $k$ by $-k-1$
in the seed specialization gives
{\normalsize
	\[
	F_0(n,k)=
	\frac{
		2^{a+n-2c-2m+2k+2}
		\Gamma(n+2c-a-1)
		\Gamma(a-3n+2m-2k-2)
	}{
		\Gamma(a-n)\Gamma(m-k-n)
		\Gamma(c-a+n-\tfrac12)
		\Gamma(c+m-k-1-n)
	}.
	\]
}
Applying the Gamma reflection formula and normalizing
by a factor independent of $n$ and $k$, we obtain
{\small
	\[
	F(n,k)=
	\frac{
		\sqrt{\pi}\,2^{a+n+2(2-c-m+k)}
		\Gamma(n+2c-a-1)\Gamma(n+1-a)
		\Gamma(k+n+1-m)\Gamma(k+n+2-c-m)
	}{
		\Gamma(c-a+n-\tfrac12)
		\Gamma(3n+2k+3-a-2m)
	}.
	\]
}

\smallskip
\noindent\textit{(ii) The seed \texttt{3F2-1}.}
For Theorems~\ref{thm:425} and~\ref{thm:429},
we specialize \texttt{3F2-1}
\cite[Theorem~2.1, (2.7)]{HouMu} with
\[
[A,B,C,D]=[-1,-1,0,1],\qquad
[a_0,b_0,c_0,d_0,k_0]
=[0,0,\tfrac12,\tfrac12,0],
\]
where $K=0$ and $K=-1$, respectively, and set $m=0$.
Replacing $k$ by $-k-1$ and $-k$, respectively,
and applying the Gamma reflection formula together
with suitable normalizations, we obtain the following terms.

For Theorem~\ref{thm:425},
{\footnotesize
	\[
	\widetilde F(n,k)=
	\frac{
		8(-1)^k4^{2+c+d-2a-2b}
		\Gamma(n+c-a+\tfrac12)
		\Gamma(n+c-b+\tfrac12)
		\Gamma(2n+d-a+\tfrac12)
		\Gamma(2n+d-b+\tfrac12)
		\Gamma(k+\tfrac32-c)
	}{
		\pi^2\Gamma(n+k+2-a)
		\Gamma(n+k+2-b)
		\Gamma(3n+c+d-a-b)
		\Gamma(n+d-\tfrac12-k)
	}.
	\]
}

For Theorem~\ref{thm:429},
{\footnotesize
	\thinmuskip=1mu
	\medmuskip=1mu
	\thickmuskip=2mu
	\[
	\widetilde F(n,k)=
	\frac{
		32(-1)^n4^{c+d-2a-2b}
		\Gamma(n+c-a+\tfrac12)
		\Gamma(n+c-b+\tfrac12)
		\Gamma(2n+d-a+\tfrac12)
		\Gamma(2n+d-b+\tfrac12)
		\Gamma(n+k+\tfrac12-c)
		\Gamma(k+\tfrac12-d)
	}{
		\pi^3
		\Gamma(2n+k+1-a)
		\Gamma(2n+k+1-b)
		\Gamma(3n+c+d-a-b)
	}.
	\]
}

In both cases, we apply the same auxiliary difference
transformation as in Section~\ref{sec:proof-427}.
More precisely, we set
\[
E(n,k)=\frac{\widetilde F(n,k)}{3n+c+d-a-b},
\qquad
H(n,k)=kE(n,k),
\]
and
\begin{align*}
	F(n,k)
	&=\widetilde F(n,k)+\Delta_k H(n,k)\\
	&=(3n+c+d-a-b-k)E(n,k)+(k+1)E(n,k+1).
\end{align*}
The boundary conditions are verified in the same manner
as in the proof of Theorem~\ref{thm:427}.

\smallskip
\noindent\textit{(iii) The Gauss ${}_2F_1$ seed.}
For Theorem~\ref{thm:A}, we substitute
\[
[A,B,C,K]=[-2,-1,1,1],
\qquad
[a_0,b_0,c_0,k_0]=[1,1,1,\tfrac12]
\]
into the Gauss ${}_2F_1$ seed \cite{AuSeeds}
to obtain $F_0(n,k)$. To remove the common zero
factors at $a=b=-1$, we set
\[
F(n,k)=
\frac{
	12\pi^2 4^{b+1}\sin(\pi(a+m+\tfrac32))
}{
	\sin(\pi(a+1))\sin(\pi(b+1))
}F_0(n,k).
\]
This normalization reduces the required order of
coefficient extraction from three to one.

\smallskip
\noindent\textit{(iv) The Watson ${}_3F_2$ seed.}
For Theorem~\ref{thm:E}, substituting
\[
[A,B,C,K]=[0,0,1,1],
\qquad
[a_0,b_0,c_0,k_0]=[\tfrac12,\tfrac12,0,0]
\]
into the Watson ${}_3F_2$ seed \cite{AuSeeds},
we obtain
{\footnotesize
	\thinmuskip=1mu
	\medmuskip=1mu
	\thickmuskip=2mu
	\[
	F(n,k)=
	\frac{
		4^{c+n-a-b-1}
		\Gamma(c-a+n)
		\Gamma(2a+1+m+k+n)
		\Gamma(c-b+n)
		\Gamma(2b+n+1+m+k)
		\Gamma(c+2n+m+k)
	}{
		\Gamma(a+\tfrac12)
		\Gamma(n+1+m+k)
		\Gamma(b+\tfrac12)
		\Gamma(2c+3n+m+k)
		\Gamma(-a-b-\tfrac12+c+n)
		\Gamma(a+b+\tfrac32+m+k+n)
	}.
	\]
}
No further normalization is required in this case.

\subsection{Expansion centers and coefficient operators}

Table~\ref{tab:summary} summarizes the coefficient-extraction
operators and expansion centers for the remaining identities.
The operators obtained by \texttt{FindOperator} act on
$G(n,0)$ for Theorems~\ref{thm:421}, \ref{thm:423},
\ref{thm:425}, and~\ref{thm:429}, and on $G(n-1,0)$
otherwise. Here $[1]$ denotes the constant term.
The last column lists earlier proof methods, excluding
proofs of the underlying nonharmonic identities alone.
Section numbers refer to Palant~\cite{Palant2026}.
A dash indicates that no earlier proof was found.

\begingroup
\setlength{\intextsep}{2pt}
\begin{table}[H]
	\centering
	\caption{Expansion centers, coefficient-extraction
		operators, and earlier proof methods.}
	\label{tab:summary}
	\footnotesize
	\thinmuskip=1.5mu
	\medmuskip=2mu
	\thickmuskip=3mu
	\setlength{\tabcolsep}{1.8pt}
	\renewcommand{\arraystretch}{1.25}
	\begin{tabular}{@{}clll@{}}
		\hline
		Identity
		& Expansion center
		& Coefficient-extraction operator
		& Earlier method \\
		\hline
		
		\eqref{eq:421a}
		& $(a,c,m)=(0,0,0)$
		& $-[m]$
		& Beta integrals and dilogarithms (\S~5.1)\\
		\eqref{eq:421b}
		&
		& $2[a]+[c]-[m]$
		& Beta moments, $t=-1$ (\S~5.2)\\[3pt]
		
		\eqref{eq:423}
		& $(a,c,m)=(0,0,0)$
		& $[a]+\tfrac12[c]-\tfrac12[m]$
		& Beta moments, $t=2$ (\S~5.3)\\[3pt]
		
		\eqref{eq:425a}
		& $(a,b,c,d)=(1,1,1,1)$
		& $-2[a-1]-[c-1]-[d-1]$
		& Differentiated Gauss sum (\S~6)\\
		\eqref{eq:425b}
		&
		& $-[a-1]-[c-1]$
		& Differentiated Gauss sum (\S~6)\\[3pt]
		
		\eqref{eq:429a}
		& $(a,b,c,d)=(0,0,0,0)$
		& $4[a]+[c]+3[d]$
		& ${}_4F_3(-1)$ acceleration (\S~8)\\[3pt]
		
		\eqref{eq:A1}
		& $(a,b,c,m)=(-1,-1,0,0)$
		& $2[a+1]+2[b+1]+2[c]-[m]$
		& Dougall acceleration (\S~9)\\
		\eqref{eq:A2}
		&
		& $-2[a+1]+2[b+1]-2[c]+[m]$
		& Dougall acceleration (\S~9)\\[3pt]
		
		\eqref{eq:B1}
		& $(a,c,m)=(-1,0,0)$
		& $-3[1]$
		& Whipple's transformation \cite{Chu2020}\\
		\eqref{eq:B2}
		&
		& $\tfrac38[1]+\tfrac38[c^2]
		+\tfrac3{16}[(a+1)c]-\tfrac3{32}[cm]$
		& Generating functions (\S~10)\\[3pt]
		
		\eqref{eq:D1}
		& $(a,c,m)=(0,1,0)$
		& $\tfrac{5\pi^2}{6}[1]-4[(c-1)^2]
		-2[a(c-1)]+[(c-1)m]$
		& ---\\
		\eqref{eq:D2}
		&
		& $-\tfrac12[c-1]$
		& ---\\[3pt]
		
		\eqref{eq:E1}
		& $(a,b,c,m)=(0,0,1,0)$
		& $\tfrac{16\pi^4}{3}[1]-32\pi^2[a^2]+16\pi^2[ab]$
		& ---\\
		\eqref{eq:E2}
		&
		& $\tfrac{3\pi^2}{4}[a]
		+\tfrac{\pi^2}{2}[c-1]-\pi^2[m]$
		& ---\\
		
				\hline
	\end{tabular}
\end{table}
\endgroup

The coefficient-extraction operators act on $F(1,k)$ for
Theorems~\ref{thm:421} and~\ref{thm:423},
and on $F(0,k)$ otherwise.

Most of the resulting series can be evaluated directly
by \textit{Mathematica}.
For \eqref{eq:A1} and \eqref{eq:A2}, both operators yield
$192t(2,1)=24\pi^2\log 2-84\zeta(3)$
by Hoffman's identity \cite{Hoffman2019}.
For \eqref{eq:B1}, we use the classical identity
\[
\sum_{k=0}^{\infty}
\frac{4^k}{(2k+1)^2\binom{2k}{k}}=2G,
\]
while \eqref{eq:B2} follows from the procedure
\texttt{SumToL} in our Maple package \texttt{HyperGammaSum}.

\endgroup

\clearpage
\appendix
\section{Evaluation of the auxiliary series by Dougall's formula}
\label{app:auxiliary-summation}
Let $f_k(a,b,m)=F(0,k;a,b,m)$, where $F$ denotes the normalized term
in the proof of Theorem~\ref{thm:C}. Put
\[
 d_k(m)=f_k(-1-m,-1,m),\qquad \Phi(m)=\sum_{k=0}^{\infty}d_k(m).
\]
For any function $h$ holomorphic near $(-1,-1,0)$, substitution of
$a+1=-m$ and $b+1=0$ in its Taylor expansion gives
\[
 \mathcal L_2 h
 =\tfrac12\bigl([(a+1)^2]+[m^2]-[(a+1)m]\bigr)h
 =\tfrac12[m^2]h(-1-m,-1,m).
\]
Using $\Gamma(-\tfrac12)=-2\sqrt\pi$, we obtain
\[
 d_k(m)=\frac{\sqrt\pi\cos^2(\pi m)}4
 \frac{(1+m+2k)\Gamma(k+\tfrac12)\Gamma(1-3m)\Gamma(3k+1+3m)}
 {\Gamma(\tfrac12-m)\Gamma(k+\tfrac32+m)\Gamma(3k+3)}.
\]
For $|m|\le r<1/3$, the Gamma ratio estimate gives
$d_k(m)=O_r((k+1)^{-2+2r})$ uniformly. Thus
\begin{equation}\label{app:Phicalc}
 \sum_{k=0}^{\infty}\mathcal L_2 f_k
 =\tfrac12\sum_{k=0}^{\infty}[m^2]d_k(m)
 =\tfrac12[m^2]\Phi(m).
\end{equation}
Using $(z)_{3k}=3^{3k}\prod_{j=0}^{2}((z+j)/3)_k$ and
\[
 \frac{1+m+2k}{1+m}
 =\frac{(\tfrac32+\tfrac m2)_k}{(\tfrac12+\tfrac m2)_k},
\]
we obtain
\begin{equation}\label{app:phi-five-four}
 \Phi(m)=d_0(m)\,{}_5F_4\!\left(
 \begin{matrix}
 1+m,\ \tfrac32+\tfrac m2,\ \tfrac12,\ \tfrac13+m,\ \tfrac23+m\\
 \tfrac12+\tfrac m2,\ \tfrac32+m,\ \tfrac53,\ \tfrac43
 \end{matrix}\,;1\right),
\end{equation}
where
\[
 d_0(m)=\frac{\pi(1+m)\cos^2(\pi m)\Gamma(1-3m)\Gamma(1+3m)}
 {8\Gamma(\tfrac12-m)\Gamma(\tfrac32+m)}.
\]
In Dougall's nonterminating summation formula \cite[Eq.~16.4.9]{DLMF},
take $A=1+m$, $B=\tfrac12$, $C=\tfrac13+m$ and $D=\tfrac23+m$.
Since $\Re(1+A-B-C-D)=\Re(\tfrac12-m)>0$, the \({}_5F_4\) in
\eqref{app:phi-five-four} equals
\[
 \frac{\Gamma(\tfrac32+m)\Gamma(\tfrac53)\Gamma(\tfrac43)\Gamma(\tfrac12-m)}
 {\Gamma(2+m)\Gamma(\tfrac76)\Gamma(\tfrac56)\Gamma(1-m)}.
\]
The recurrence and reflection formulas give
\[
 \frac{\Gamma(\tfrac53)\Gamma(\tfrac43)}
 {\Gamma(\tfrac76)\Gamma(\tfrac56)}=\frac4{3\sqrt3},
 \qquad \Gamma(1-z)\Gamma(1+z)=\frac{\pi z}{\sin(\pi z)}.
\]
Consequently,
\begin{equation}\label{app:phi-trig}
 \Phi(m)=\frac{\pi\sqrt3}{18}\cos^2(\pi m)
 \frac{\Gamma(1-3m)\Gamma(1+3m)}{\Gamma(1-m)\Gamma(1+m)}
 =\frac{\pi\sqrt3}{6}\frac{\sin(\pi m)\cos^2(\pi m)}{\sin(3\pi m)}.
\end{equation}
The reduction of \eqref{app:phi-five-four} to \eqref{app:phi-trig} can also
be carried out with \texttt{HGSum} in our Maple package \texttt{HyperGammaSum}.
Expanding at the removable singularity $m=0$, we find
\[
 \Phi(m)=\frac{\pi\sqrt3}{18}+\frac{\sqrt3\,\pi^3}{54}m^2+O(m^4).
\]
It follows from \eqref{app:Phicalc} that
$\displaystyle\sum_{k=0}^{\infty}\mathcal L_2f_k
 =\frac12[m^2]\Phi(m)=\frac{\pi^3}{36\sqrt3}$, as required.

\section*{Acknowledgments}

The second author thanks Professor Qing-Hu Hou for his valuable
guidance and Kam Cheong Au for providing the software packages
used in this work. OpenAI's ChatGPT assisted with proof exploration,
mathematical derivations, symbolic computations, software development,
and LaTeX typesetting. The authors take full responsibility for
the content of this article.

\end{document}